\documentclass[11pt,reqno]{amsart}
\usepackage[T1]{fontenc}
\usepackage{lmodern}
\usepackage{amsmath,amssymb,mathtools}
\usepackage{microtype}
\usepackage[letterpaper,textwidth=5.95in,textheight=8.62in,centering,headheight=14pt,headsep=16pt]{geometry}
\usepackage{hyperref}
\hypersetup{hidelinks,bookmarksnumbered=true,
  pdftitle={Complete stable minimal surfaces in Euclidean four-space are holomorphic},
  pdfkeywords={minimal surface, stability, Gauss map, holomorphic curve}}
\allowdisplaybreaks[1]
\newtheorem{theorem}{Theorem}[section]
\newtheorem{lemma}[theorem]{Lemma}
\newtheorem{proposition}[theorem]{Proposition}
\numberwithin{equation}{section}
\newcommand{\R}{\mathbb R}
\newcommand{\C}{\mathbb C}
\newcommand{\CP}{\mathbb{CP}}
\newcommand{\A}{\mathcal A}
\newcommand{\B}{\mathcal B}
\newcommand{\K}{K_\Sigma}
\newcommand{\NC}{N_{\C}\Sigma}
\newcommand{\db}{\bar\partial}
\newcommand{\T}{\mathcal T}
\newcommand{\trp}{\mathsf t}
\newcommand{\dd}{\mathrm d}
\newcommand{\dxdy}{\,\dd x\,\dd y}
\newcommand{\dv}{\,\dd\mu_g}
\newcommand{\ip}[2]{\langle #1,#2\rangle}
\newcommand{\norm}[1]{\lVert #1\rVert}
\newcommand{\cpt}{\Gamma^\infty_c}
\newcommand{\supp}{\operatorname{supp}}
\newcommand{\qmap}{\mathsf q}
\newcommand{\mat}[1]{\begin{pmatrix}#1\end{pmatrix}}
\newcommand{\doiurl}[2]{\href{https://doi.org/#1}{#2}}

\begin{document}
\title[Stable minimal surfaces in $\R^4$]{Complete stable minimal surfaces in $\R^4$ are holomorphic}
\author[Y. Li, Y. Wu, J. Zhou]{Yuxiang Li, Yunqing Wu, Jie Zhou}
\address{
	Department of Mathematical Sciences\\
	Tsinghua University, Beijing, People's Republic of China}
\email{liyuxiang@tsinghua.edu.cn}
\address{
	The Institute of Geometry and Physics\\
	University of Science and Technology of China, Hefei, Anhui, People's Republic of China}
\email{yqwu19@ustc.edu.cn}
\address{
	School of Mathematical Sciences \\
	Capital Normal University, Beijing, People's Republic of China}
 \email{zhoujiemath@cnu.edu.cn}   

\begin{abstract}
We prove that a complete stable minimal immersion of a connected
oriented surface without boundary into Euclidean four-space is
holomorphic with respect to a constant orthogonal complex structure.
This removes the parabolicity hypothesis from a theorem of Micallef.
 We also construct complete stable minimal
embeddings of the disc in $\R^6$ that are holomorphic for no constant
orthogonal complex structure, showing that the dimension is optimal.
\end{abstract}
\maketitle

\section{Introduction}

It is well known that holomorphic curves in $\C^2$ are stable
minimal surfaces. A natural question is whether a complete stable
minimal surface in $\R^4$ is holomorphic with respect to some
constant orthogonal complex structure. Kawai \cite[p.~377]{Kawai}
posed this question in 1984 and answered it for entire graphs.
Micallef \cite[Theorem~I]{Micallef} proved holomorphicity for
conformally parabolic surfaces, a class that includes surfaces of
finite total curvature and surfaces with quadratic area growth.
He also proved holomorphicity when one component of the Gauss map
omits an open subset of the sphere \cite[Theorem~II]{Micallef}.
Complete bounded holomorphic discs in $\C^2$, such as those
constructed by Jones \cite{Jones}, show that complete stable
minimal immersions need not be conformally parabolic. We prove
holomorphicity for all complete stable minimal immersions into
$\R^4$.

\begin{theorem}\label{thm:main}
Suppose that $F\colon\Sigma\to\R^4$ is a minimal immersion of a
connected oriented surface without boundary and that the induced
metric $g$ is complete. Then $F$ is stable if and only if there is a constant
orthogonal complex structure $J$ on $\R^4$ such that
\[
                   \dd F\circ j=J\circ\dd F ,
\]
where $j$ is the complex structure of the oriented Riemannian
surface $(\Sigma,g)$.
\end{theorem}

Stability here means nonnegativity of the second variation of area for
every compactly supported smooth normal field on $\Sigma$. Either
ambient orientation is allowed for $J$. Throughout the paper the
immersion has no branch points.

The dimension in Theorem~\ref{thm:main} is optimal. Arezzo, Micallef
and Pirola \cite{AMP} constructed complete stable minimal surfaces
of finite total curvature that are nonholomorphic in sufficiently
high even dimensions. Section~\ref{sec:six} gives counterexamples
already in $\R^6$, the next even dimension. An immersion is
\emph{linearly full} if its image lies in no proper affine subspace
of the ambient space.

\begin{theorem}\label{thm:six}
There exists a complete, linearly full, stable conformal minimal
embedding $F\colon\mathbb D\to\R^6$ of the unit disc such that no
constant orthogonal complex structure $J$ on $\R^6$ satisfies
$\dd F\circ j=J\circ\dd F$. There are examples with $F$ proper in
$\R^6$ and others with $F(\mathbb D)$ bounded.
\end{theorem}

As the disc is simply connected, these examples are stable on every
cover. In particular, parabolicity is essential in the Euclidean
case of the holomorphicity theorem of Li and Wang \cite{LW},
which assumes stability on finite covers. Related results under
this stability hypothesis are discussed in \cite{FS,Fraser}.

\subsection*{Outline of the proofs}
For Theorem~\ref{thm:main}, we suppose that both Gauss map components
are nonconstant. The mixed term of the index form then yields, by
duality, a meromorphic section with a simple pole and finite
$L^2$ norm away from the pole. The quaternionic position matrix
based at the pole cancels the singularity and converts the sum of
two second variations into a Dirichlet integral of the cutoff
weighted by the squared extrinsic distance. Distance cutoffs make
this integral tend to zero. The mixed term then forces the
resulting normal fields to vanish at the pole, where their joint
value is nonzero. For Theorem~\ref{thm:six}, we combine the complex
differentials of a stable incomplete disc in $\R^4$ and a planar
disc, with holomorphic weights taken from a complete holomorphic
embedding in $\C^2$. The weighted sum preserves stability, and
its planar projections recover the embedding used to ensure
completeness.

\section{The two normal lines}\label{sec:geometry}

\subsection{The Gauss map}
It is well known that the Grassmannian $G_2^+(\R^4)$ of oriented
two-planes in $\R^4$ is identified with the complex quadric
in $\CP^3$ \cite{HO}. We now describe its identification with
$\CP^1\times\CP^1$.
We use the complex-linear isometry
$\qmap\colon\C^4\to\operatorname{Mat}_{2\times2}(\C)$ defined by
\[
 \qmap(v)=\mat{v_1+i v_2&v_3+i v_4\\-v_3+i v_4&v_1-i v_2},
 \qquad \ip{U}{V}=\tfrac12\operatorname{tr}(UV^*).
\]
Here $V^*$ denotes the conjugate transpose of $V$, and Hermitian
products are linear in the first argument. Let
$E=\left(\begin{smallmatrix}0&-1\\1&0\end{smallmatrix}\right)$.
Componentwise complex conjugation on $\C^4$ corresponds under $\qmap$
to the map $\tau(U)=E\overline U E^{\trp}$, so that
$\tau(\qmap(v))=\qmap(\bar v)$. The determinant and Hermitian product satisfy
\begin{equation}\label{eq:quaternion}
 \det\qmap(v)=\sum_{\ell=1}^4 v_\ell^2 \quad (v\in\C^4),
 \qquad
 \qmap(v)^*\qmap(v)=|v|^2 I \quad (v\in\R^4).
\end{equation}

Under this linear change of coordinates, the quadric consists of
projective classes of nonzero rank-one matrices. Each such matrix
has the form $ab^{\trp}$ for nonzero column vectors $a,b\in\C^2$.
Its projective class is uniquely
determined by its column and row directions $([a],[b])$.
This gives the Segre identification with $\CP^1\times\CP^1$.
Under this identification, the Fubini--Study metric induced on the
quadric by $\CP^3$ agrees with the product of the Fubini--Study metrics
on the two factors, with the same normalization throughout
\cite[\S~0, p.~2]{CK}.

Let $F\colon\Sigma\to\R^4$ be an oriented minimal immersion and set
$X=\qmap(F)$. In a positively oriented conformal coordinate
$z=x+iy$ with $g=e^{2u}|dz|^2$, minimality implies that $X_z$ is
holomorphic. By conformality and \eqref{eq:quaternion}, $X_z$ has
zero determinant. Since $F$ is an immersion, $X_z$ has rank one
everywhere and therefore admits a local holomorphic factorization.
For suitable nowhere vanishing holomorphic columns $a,b$ we have
\begin{equation}\label{eq:spin}
 X_z=ab^{\trp},\qquad
 X_{\bar z}=\tau(X_z)=(E\bar a)(E\bar b)^{\trp},
 \qquad e^{2u}=|a|^2|b|^2 .
\end{equation}
The column and row lines define the two holomorphic maps
$g_a=[a]$ and $g_b=[b]$ from $\Sigma$ to $\CP^1$.

If $g_a$ is constant, all the matrices $X_z$ lie in a fixed complex
two-plane $W=\{a_0v^{\trp}:v\in\C^2\}$. The determinant vanishes
identically on $W$, so $W$ is totally isotropic for the complex
bilinear extension of the Euclidean metric. Positivity of the real
metric implies $W\cap\tau(W)=0$. Hence the endomorphism acting by
$i$ on $W$ and by $-i$ on $\tau(W)$ is the complexification of an
orthogonal complex structure $J$ on $\R^4$. Since $JF_z=iF_z$,
the immersion is $J$-holomorphic. The same conclusion holds when
$g_b$ is constant, by transposition. Thus it suffices to rule out
simultaneous variation of the two Gauss components.

Let $S_a$ and $S_b$ be the line subbundles of $\Sigma\times\C^2$
whose fibers at $p\in\Sigma$ are
\[
 (S_a)_p=\C a(p),\qquad (S_b)_p=\C b(p).
\]
Equivalently, $S_a=g_a^*\mathcal O(-1)$ and $S_b=g_b^*\mathcal O(-1)$,
where $\mathcal O(-1)$ is the tautological line bundle over $\CP^1$.
Their holomorphic duals are denoted by $\A=S_a^*$ and $\B=S_b^*$.
Under the identification $a\otimes b\mapsto ab^{\trp}$ of
$\C^2\otimes\C^2$ with the space of $2\times2$ complex matrices, the
restriction of the complexified differential $\dd X$ to
$T^{1,0}\Sigma$ takes values in $S_a\otimes S_b$. In a local
holomorphic coordinate $z$, it sends $\partial_z$ to
$X_z=ab^{\trp}$, which corresponds to $a\otimes b$. Since $X_z$
is holomorphic by minimality and nowhere zero because $F$ is an
immersion, this defines a holomorphic line bundle isomorphism
$T^{1,0}\Sigma\simeq S_a\otimes S_b$. Taking duals and using
$\K=(T^{1,0}\Sigma)^*$, we obtain
\begin{equation}\label{eq:canonical}
             \A\otimes\B\simeq (S_a\otimes S_b)^*\simeq\K .
\end{equation}
If $a^\vee,b^\vee$ denote the dual frames, then
$a^\vee\otimes b^\vee$ takes the value one on $a\otimes b$.
Its image under \eqref{eq:canonical} therefore takes the value one
on $\partial_z$ and is equal to $dz$. We normalize the
Hermitian metrics on $\K$ and $\overline{\K}$ by
$|dz|=|d\bar z|=e^{-u}$, so \eqref{eq:canonical} is an isometry by
\eqref{eq:spin}. In particular, for a section $f$ of a Hermitian
holomorphic bundle with Chern connection $\nabla$,
\[
            |\db f|^2\dd\mu_g=|\nabla_{\bar z}f|^2\dxdy .
\]

\subsection{The complex index form}
Let $D$ be the Euclidean connection along the immersion, and let
$(\cdot)^\top$ and $(\cdot)^\perp$ denote the orthogonal projections
onto the tangent and normal bundles, respectively. For a section
$s$ of $\NC$, define
\[
          \T_zs=(D_zs)^\top .
\]

We write $Q$ for one quarter of the complexified index form.
In our conventions the form corresponding to Micallef's stability
inequality \cite[eq.~(2.2)]{Micallef} is
\begin{equation}\label{eq:index}
 Q(s,t)=\int_\Sigma\left(
      \ip{D^\perp_{\bar z}s}{D^\perp_{\bar z}t}
      -\ip{\T_zs}{\T_zt}\right)\dxdy .
\end{equation}
All expressions integrated against $\dd x\,\dd y$ represent global
densities. For $s$ smooth and compactly supported, the sum
of the second variations along its real and imaginary parts is
\[
 \int_\Sigma\bigl(|Ds|_g^2-2|(Ds)^\top|_g^2\bigr)\dv .
\]
Integration by parts in the flat ambient bundle yields
$\int_\Sigma|D_zs|^2\dxdy=\int_\Sigma|D_{\bar z}s|^2\dxdy$.
The preceding expression therefore equals $4Q(s,s)$. It follows
that stability is equivalent to nonnegativity of the Hermitian form
$Q$. In particular, stability implies
\begin{equation}\label{eq:cs}
              |Q(s,t)|^2\le Q(s,s)Q(t,t).
\end{equation}
By density the same assertions hold for compactly supported
$W^{1,2}$ normal sections.

\subsection{The mixed term}
Let $\NC$ carry the holomorphic structure induced by the $(0,1)$-part
of the normal connection $D^\perp$. To compute the restriction of
$\T_z$ to each normal line, we set
\[
      c_a=\frac{\det(a,a_z)}{|a|^2},\qquad
      c_b=\frac{\det(b,b_z)}{|b|^2},\qquad
      \alpha=|c_a|^2,\quad\beta=|c_b|^2 .
\]
Thus the projection of $a_z$ onto $a^\perp$ is $c_a E\bar a$,
and similarly for $b$. In particular, the open set
\[
      \Omega=\{p\in\Sigma:\dd g_a(p)\ne0,\ \dd g_b(p)\ne0\}
             =\{\alpha\beta>0\}
\]
is independent of the chosen coordinates and frames.

\begin{lemma}\label{lem:lines}
There is an orthogonal holomorphic splitting, isometric for the
induced metrics,
\begin{equation}\label{eq:split}
   \NC=L\oplus M,\qquad
   L=\A\otimes\B^{-1},\qquad M=\B\otimes\A^{-1}.
\end{equation}
The restrictions $\T_z|_L$ and $\T_z|_M$ both take values in
$\C X_{\bar z}$, and
\begin{equation}\label{eq:potentials}
 |\T_zs|^2=\beta|s|^2\quad(s\in L),\qquad
 |\T_zt|^2=\alpha|t|^2\quad(t\in M).
\end{equation}
Consequently, for $s\in\cpt(L)$ and $t\in\cpt(M)$,
\begin{equation}\label{eq:mixed}
                 Q(s,t)=-\int_\Sigma\ip{\T_zs}{\T_zt}\dxdy .
\end{equation}
The pairing in this integral is pointwise nondegenerate on $\Omega$.
\end{lemma}

\begin{proof}
Under \eqref{eq:split}, the frames $a^\vee\otimes b$ and
$a\otimes b^\vee$ correspond, respectively, to
\begin{equation}\label{eq:frames}
 n_L=\sqrt2\,\frac{E\bar a}{|a|^2}b^{\trp},\qquad
 n_M=\sqrt2\,a\frac{(E\bar b)^{\trp}}{|b|^2}.
\end{equation}
They are orthogonal to one another and to $X_z,X_{\bar z}$.
Their lengths are $|b|/|a|$ and $|a|/|b|$. Under a change of
frames $a\mapsto r a$, $b\mapsto s b$, they transform by $s/r$
and $r/s$, respectively. Thus the identifications are isometric
and agree on overlaps.

The formula
\[
 \partial_{\bar z}\left(\frac{E\bar a}{|a|^2}\right)
       =-\frac{\overline{c_a}}{|a|^2}a
\]
and its counterpart for $b$ imply that the $\bar z$-derivatives of
both frames are tangential. Hence the splitting is holomorphic.
On differentiating \eqref{eq:frames} in the $z$-direction, only the
components of $b_z$ orthogonal to $b$ and of $a_z$ orthogonal to
$a$ contribute to the respective tangential projections. More
precisely,
\[
   \T_z n_L=\frac{\sqrt2\,c_b}{|a|^2}X_{\bar z},
   \qquad
   \T_z n_M=\frac{\sqrt2\,c_a}{|b|^2}X_{\bar z}.
\]
Since $|X_{\bar z}|^2=|a|^2|b|^2/2$, this proves
\eqref{eq:potentials}. Orthogonality of the two summands eliminates
the derivative term in \eqref{eq:index} for sections in opposite
summands. On $\Omega$, both restrictions of $\T_z$ are isomorphisms
onto the same line, which proves the last assertion.
\end{proof}

\section{A meromorphic section from stability}\label{sec:pole}

The images of $\T_z|_L$ and $\T_z|_M$ both lie in the complex
tangent line $\C X_{\bar z}$. At each point of $\Omega$, both
restrictions are nonzero, so they send nonzero vectors in $L$ and $M$
to nonzero vectors in the same Hermitian line. The inner product of
these images is therefore nonzero, and the pairing in the integrand
of \eqref{eq:mixed} is pointwise nondegenerate on $\Omega$.
To turn this observation into a global estimate,
we first express the $\db$-energy on $\B$ as the sum of two
diagonal terms of $Q$. The same calculation on $\A$ will be used
after the construction of the meromorphic section.

\subsection{A sum of two second variations}
Let $a=(a_1,a_2)^{\trp}$ be a local holomorphic frame of $S_a$,
and let $a^\vee$ be its dual frame, characterized by $a^\vee(a)=1$.
The restrictions of the two coordinate functionals on $\C^2$ to
$S_a$ are $a_1a^\vee$ and $a_2a^\vee$. Their Hermitian metric duals
are the smooth sections of $\A^{-1}=S_a$ given by
\[
 \xi_{a,1}=\frac{\bar a_1}{|a|^2}\,a,\qquad
 \xi_{a,2}=\frac{\bar a_2}{|a|^2}\,a .
\]
We write $\xi_a$ for the column with entries $\xi_{a,1}$ and
$\xi_{a,2}$. In the frame $a$, its coefficient column is
$\bar a/|a|^2$. Equivalently,
the two entries of $\xi_a$ are the orthogonal projections of the
standard basis vectors onto $S_a$. The corresponding column for
$S_b$ is denoted by $\xi_b$.

If $P_a$ denotes orthogonal projection onto $S_a$, then
\[
 \partial_{\bar z}\left(\frac{\bar a}{|a|^2}\right)
   =\frac{\overline{(I-P_a)a_z}}{|a|^2}.
\]
Since the frame $a$ has length $|a|$, the following identities hold
for the direct sum metric,
\begin{equation}\label{eq:dual}
 |\xi_a|^2=1,\qquad
 \ip{\nabla_{\bar z}\xi_a}{\xi_a}=0,\qquad
 |\nabla_{\bar z}\xi_a|^2=\alpha .
\end{equation}
For $\xi_b$ the same formulas hold with $\beta$ in place of $\alpha$.

\begin{lemma}\label{lem:trace}
If a smooth pair $w=(w_1,w_2)^{\trp}$ of sections of
$\B^{-1}$ on an open set $V\subset\Sigma$ satisfies
\begin{equation}\label{eq:pair}
 \ip{\nabla_{\bar z}w}{w}=0,\qquad
 |\nabla_{\bar z}w|^2=\beta|w|^2 ,
\end{equation}
then for every $f\in\cpt(V,\A)$ the sections $fw_i$ of $L$ satisfy
\begin{equation}\label{eq:weighted}
       \sum_{i=1}^2 Q(fw_i,fw_i)
            =\int_V |w|^2|\db f|^2\dv .
\end{equation}
The same identity holds with $\A,\B$ interchanged, $M$ in place of
$L$, and $\alpha$ in place of $\beta$.
\end{lemma}

\begin{proof}
The splitting in Lemma~\ref{lem:lines} is holomorphic. Hence the
two terms of
\[
       D^\perp_{\bar z}(fw)=(\nabla_{\bar z}f)w+
                                       f\nabla_{\bar z}w
\]
are orthogonal by \eqref{eq:pair}. The squared norm of the second
term equals $\beta|f|^2|w|^2$, which is exactly
$\sum_i|\T_z(fw_i)|^2$ by \eqref{eq:potentials}. The integrand in
\eqref{eq:index} therefore reduces, after summation, to
$|w|^2|\nabla_{\bar z}f|^2$. The calculation for $M$ is identical.
\end{proof}

In particular, \eqref{eq:dual} and the assertion for $M$ imply
\begin{equation}\label{eq:unweighted}
 \sum_{i=1}^2 Q(f\xi_{a,i},f\xi_{a,i})=\norm{\db f}_{L^2}^2
                   \qquad (f\in\cpt(\B)).
\end{equation}
These identities hold for any minimal immersion. When the immersion
is stable, each summand is nonnegative and is therefore bounded by
the sum.

\subsection{A local estimate and its dual}
We now assume that $F$ is stable and that $\Omega$ is nonempty.

\begin{lemma}\label{lem:estimate}
For every $p\in\Omega$ there is a coordinate disc $U\subset\subset\Omega$
about $p$ with the following property. For each smooth compactly
supported $\B^{-1}$-valued $(1,1)$-form $\eta$ on $U$, there is a
constant $C_\eta$ such that every $f\in\cpt(\B)$ satisfies
\begin{equation}\label{eq:estimate}
 \left|\int_\Sigma f\eta\right|\le C_\eta\norm{\db f}_{L^2}.
\end{equation}
\end{lemma}

\begin{proof}
Since $|\xi_a|=1$, one entry $\xi_{a,i}$ is nowhere zero on a
sufficiently small disc $U$ about $p$. We claim that there is an
$s\in\cpt(U,L)$ such that for every $f\in\cpt(\B)$,
\[
            \int_\Sigma f\eta=Q(f\xi_{a,i},s).
\]
In a local frame $e_{\B}$ of $\B$ we write
$\eta=H e_{\B}^{-1}\,\dd x\wedge\dd y$. By
Lemma~\ref{lem:lines}, the smooth function
\[
     m=-\ip{\T_z(e_{\B}\xi_{a,i})}{\T_z n_L}
\]
has no zeros on $U$, since its two arguments are nonzero vectors
in the same complex line. Thus $s=\overline{H/m}\,n_L$ has the
required property by \eqref{eq:mixed}. Its compact support in $U$
allows extension by zero. Consequently \eqref{eq:cs} and
\eqref{eq:unweighted} imply
\[
 \left|\int_\Sigma f\eta\right|^2
   \le Q(s,s) Q(f\xi_{a,i},f\xi_{a,i})
   \le Q(s,s)\norm{\db f}_{L^2}^2 .\qedhere
\]
\end{proof}

\begin{proposition}\label{prop:pole}
For $p\in\Omega$ and $U$ as in Lemma~\ref{lem:estimate}, there
exists a meromorphic section $h$ of $\A$ with a prescribed simple
pole at $p$, holomorphic on $\Sigma\setminus\{p\}$, such that
\begin{equation}\label{eq:tail}
                   \int_{\Sigma\setminus U}|h|^2\dv<\infty .
\end{equation}
\end{proposition}

\begin{proof}
We fix a coordinate $z$ centered at $p$, a holomorphic frame $e$ of
$\A$ on $U$ and a cutoff $\rho\in C_c^\infty(U)$ equal to one near
$p$. After rescaling $e$, the desired principal part is $e/z$.
The section $\sigma=\rho e/z$ extends by zero outside $U$. Under
\eqref{eq:canonical}, $\sigma$ is a $\B^{-1}$-valued $(1,0)$-form
away from $p$. Its ordinary $\db$-derivative on the punctured
surface extends to the smooth form
\[
                 \eta=(\db\rho)\wedge(e/z)
\]
supported away from $p$. Thus $\eta$ excludes the point mass in the
distributional derivative of $\sigma$. This choice preserves the
principal part when we correct $\sigma$.

By Lemma~\ref{lem:estimate}, the rule that assigns
$-\int_\Sigma f\eta$ to $\db f$ for each $f\in\cpt(\B)$ defines
a bounded linear functional on the image of $\cpt(\B)$ under
$\db$ in $L^2(\overline{\K}\otimes\B)$. It extends by Hahn--Banach to the
whole space. The complex bilinear pairing by wedge product and
contraction identifies its continuous dual with
$L^2(\K\otimes\B^{-1})$. To check the metric in this identification,
we write the two forms locally as
\[
 u_0=\lambda\,\dd\bar z\otimes e_{\B},\qquad
 v_0=\nu\,\dd z\otimes e_{\B}^{-1}.
\]
Their squared norm densities are
$|\lambda|^2|e_{\B}|^2\dd x\,\dd y$ and
$|\nu|^2|e_{\B}|^{-2}\dd x\,\dd y$, respectively, while
$u_0\wedge v_0=2i\lambda\nu\,\dd x\wedge\dd y$. Thus the weights are reciprocal and this pairing realizes the full
continuous dual, up to a constant factor.

It follows from \eqref{eq:canonical} that there is a section
$v\in L^2(\A,\dd\mu_g)$ such that every $f\in\cpt(\B)$ satisfies
\[
          \int_\Sigma \db f\wedge v=-\int_\Sigma f\eta .
\]
In particular, $\db v=\eta$ in distributions. Local elliptic
regularity implies that $v$ is smooth on $\Sigma$ and holomorphic
near $p$. Hence $h=\sigma-v$ has the specified principal part and
is holomorphic elsewhere. Since $h=-v$ outside $U$,
\eqref{eq:tail} follows.
\end{proof}

\section{The position vector and the proof of the theorem}\label{sec:end}

The construction of $h$ used the index form on $M=\B\otimes\A^{-1}$
to test sections of $\B$. We now use $h$ to construct sections of $L$.
For this purpose we first record a second consequence of the
nondegeneracy of the mixed term.

\begin{lemma}\label{lem:vanish}
Assume that $F$ is stable. A section
$s\in W^{1,2}_{\mathrm{loc}}(L)$ vanishes almost everywhere on
$\Omega$ if there are compactly supported $W^{1,2}$ sections $s_k$
of $L$ such that $Q(s_k,s_k)\to0$ and $s_k=s$ on each compact set
for all sufficiently large $k$.
\end{lemma}

\begin{proof}
For any $t\in\cpt(\Omega,M)$, \eqref{eq:cs} implies
$Q(s_k,t)\to0$. Since $s_k=s$ on $\supp t$ for large $k$,
\eqref{eq:mixed} yields
\[
                 \int_\Omega\ip{\T_zs}{\T_zt}\dxdy=0 .
\]
In a coordinate disc in $\Omega$, the same identity holds by density
for compactly supported $W^{1,2}$ sections $t$. In particular,
$t=\psi(\T_z|_M)^{-1}\T_zs$ is admissible for any nonnegative smooth
function $\psi$ compactly supported in the disc. It follows that
$\int\psi|\T_zs|^2\dxdy=0$. By \eqref{eq:potentials} and the
positivity of $\beta$ on $\Omega$, $\T_z|_L$ is injective on the
disc. Hence $s$ vanishes almost everywhere on the disc.
\end{proof}

The position matrix based at the pole supplies a factor that cancels
the pole of $h$ and preserves the sum identity of
Lemma~\ref{lem:trace} with a distance weight.
For $p\in\Sigma$ we set
\[
             Y=X-X(p),\qquad R_p(x)=|F(x)-F(p)|.
\]
The matrix $Y$ acts on the two entries of $\xi_b$, so
\[
 w=Y\xi_b=\left(Y\frac{\bar b}{|b|^2}\right)b
\]
is a pair of sections of $\B^{-1}$.

\begin{lemma}\label{lem:position}
The pair $w$ satisfies \eqref{eq:pair} and $|w|^2=R_p^2$.
In particular, for every $f\in\cpt(\A)$,
\begin{equation}\label{eq:position}
          \sum_{i=1}^2 Q(fw_i,fw_i)
                   =\int_\Sigma R_p^2|\db f|^2\dv .
\end{equation}
\end{lemma}

\begin{proof}
The two facts needed here are
\begin{equation}\label{eq:key}
          Y^* Y=R_p^2 I,\qquad Y_{\bar z}\xi_b=0 .
\end{equation}
The first follows from \eqref{eq:quaternion}. For the second,
\eqref{eq:spin} shows that the coefficient column of
$Y_{\bar z}\xi_b$ in the frame $b$ is
\[
           (E\bar a)(E\bar b)^{\trp}\frac{\bar b}{|b|^2}=0 ,
\]
because $E$ is skew-symmetric. In consequence,
$\nabla_{\bar z}w=Y\nabla_{\bar z}\xi_b$. Since $Y$ multiplies all
Hermitian products by $R_p^2$, the identities for $\xi_b$ in
\eqref{eq:dual} imply
\[
 |w|^2=R_p^2,\qquad
 \ip{\nabla_{\bar z}w}{w}=0,\qquad
 |\nabla_{\bar z}w|^2=\beta R_p^2.
\]
Formula \eqref{eq:position} now follows from Lemma~\ref{lem:trace}.
\end{proof}

\begin{proof}[Proof of Theorem~\ref{thm:main}]
We first assume that $F$ is stable. If both Gauss components are
nonconstant,
their critical sets are discrete, so $\Omega$ is nonempty. We fix
$p\in\Omega$, choose a local holomorphic coordinate $z$ centered at $p$,
and take $h$ as in Proposition~\ref{prop:pole}, with principal part
$a^\vee/z$ in the frames of \eqref{eq:spin}. We will apply
Lemma~\ref{lem:vanish} to the two components of
\begin{equation}\label{eq:fields}
                   s=hY\xi_b=hw
                   \quad\text{on }\Sigma\setminus\{p\}.
\end{equation}

We first check their behavior at $p$. Let $W=Y\bar b/|b|^2$.
Since $Y(p)=0$, the second
identity of \eqref{eq:key} implies $W_{\bar z}(p)=0$, whereas
\[
             W_z(p)=X_z(p)\frac{\overline{b(p)}}{|b(p)|^2}=a(p).
\]
Consequently $W(z)=z a(p)+E_0(z)$, where
$|E_0(z)|=O(|z|^2)$ and $|\dd E_0(z)|=O(|z|)$. The quotient $E_0/z$ extends continuously by zero. Its derivative on the punctured disc
satisfies
\[
 \left|\dd\left(\frac{E_0}{z}\right)\right|
 \le C\left(\frac{|\dd E_0|}{|z|}+\frac{|E_0|}{|z|^2}\right)=O(1),
\]
so this extension is locally Lipschitz. Since
$h=(z^{-1}+h_0)a^\vee$ with $h_0$ holomorphic near $p$, the pair
$s$ extends across $p$ as a locally Lipschitz section of $L\oplus L$.
In the frame $a^\vee\otimes b$, its coefficient column at $p$ is
$a(p)\ne0$.

For any compactly supported real Lipschitz function $\chi$, the
sections $\chi s_i$ are now admissible in the index form. The
calculation in Lemma~\ref{lem:trace} applies pointwise almost
everywhere off $p$ with $f=\chi h$. Since $\db h=0$ there and
the sections are locally $W^{1,2}$ across $p$, integration yields
\begin{equation}\label{eq:cut}
 \sum_{i=1}^2 Q(\chi s_i,\chi s_i)
      =\frac14\int_\Sigma |\dd\chi|_g^2 |h|^2 R_p^2\dv .
\end{equation}

The intrinsic distance $r(x)=d_g(p,x)$ satisfies
$R_p(x)\le r(x)$. By completeness, the Lipschitz function
$\chi_{\scriptscriptstyle T}=\min\{1,\max\{0,2-r/T\}\}$ has compact support. Its gradient
is bounded by $1/T$ and vanishes outside $\{T\le r\le 2T\}$.
Thus stability and \eqref{eq:cut} imply, for each $i$,
\[
 0\le Q(\chi_{\scriptscriptstyle T}s_i,\chi_{\scriptscriptstyle T}s_i)
       \le \int_{\{T\le r\le 2T\}}|h|^2\dv
       \longrightarrow 0
\]
by \eqref{eq:tail}. Lemma~\ref{lem:vanish} forces both entries of
$s$ to vanish almost everywhere on $\Omega$. By continuity they vanish at $p$, in contradiction with
the nonzero value computed above. Hence one Gauss component is constant, and the construction
in Section~\ref{sec:geometry} produces the desired $J$.

Conversely, it is well known that $J$-holomorphic curves in $\R^4$
are stable minimal surfaces.
\end{proof}

\section{Stable minimal discs in six-space}\label{sec:six}

In the proof of Theorem~\ref{thm:main}, completeness enters through
the distance cutoffs. Without completeness, even a small perturbation
of a planar disc in $\R^4$ can be stable and fail to be holomorphic.
The question is how to make such a disc complete while retaining
both properties. The extra two coordinates allow us to do this by
weighting the complex differentials of the disc and a plane by two
holomorphic functions with no common zero.

\subsection{The second variation of an orthogonal sum}
For $u,v\in\C^m$ we write $u\cdot v$ for the complex bilinear
extension of the Euclidean inner product, so $|u|^2=u\cdot\bar u$.
Suppose that $X\colon\mathbb D\to\R^m$ is an
immersion, we can also assume $X$ is conformal.  
\begin{lemma}
Let $X:D\to \mathbb{R}^m$ be an immersion. Then, $X$ is conformal minimal iff 
\begin{align}\label{mse under conformal coordinate}
X_z\cdot X_z=0 \quad \text{ and } X_{z\bar{z}}=0. 
\end{align}
Assume $X$ is conformal minimal.  Then  $X$ is stable iff $I_X(V)\ge 0, \forall V\in C_c^\infty(\mathbb{D},\mathbb{R}^m)$, where 
\begin{equation}\label{eq:ambient-index}
 I_X(V)=4\int_{\mathbb D}
 \left(|V_z|^2-2\frac{|X_z\cdot V_z|^2}{|X_z|^2}\right)\dxdy .
\end{equation}
If there exists a constant complex structure on $\mathbb{R}^{m=2n}$ such that $X$ is holomorphic, then 
\begin{align}\label{hol}
X_{zz}\cdot X_{zz}=0.
\end{align}
\end{lemma}
\begin{proof}
The first parts follows from $X_z\cdot X_z=\frac{1}{4}\{|X_x|^2-|X_y|^2-2i\langle X_x,X_y\rangle\}$ and the conformal invariance of the harmonicity of the coordinate function. For the second variation, since $X$ is minimal, it is enough to calculate the variation $X+tV$. Letting $Z_t=X_z+tV_z$, then the area is 
$$A(t)=\int_{\mathbb{D}}2\sqrt{|Z_t|^4-|Z_t\cdot Z_t|^2} dxdy.$$
Since $X_z\cdot X_z=0$, we have
$Z_t\cdot Z_t=2tX_z\cdot V_z+t^2V_z\cdot V_z$ and
$$2\sqrt{|Z_t|^4-|Z_t\cdot Z_t|^2}=2|X_z|^2+4t\mathrm{Re}(X_z\cdot \overline{V_z})+t^2(2|V_z|^2-\frac{4|X_z\cdot V_z|^2}{|X_z|^2}).$$
Differentiating  yields \eqref{eq:ambient-index}.
For the last part, if $JX_x=X_y$ and $JX_y=-X_x$, then $JX_z=iX_z$ and $J X_{zz}=iX_{zz}$, which further implies $X_{zz}\cdot X_{zz}=JX_{zz}\cdot JX_{zz}=-X_{zz}\cdot X_{zz}$, and the conclusion follows.  
\end{proof}

The following lemma shows that conformality, minimality, and stability are preserved under some holomorphically weighted orthogonal sums.

\begin{lemma}\label{lem:sum}
Suppose that $G\colon\mathbb D\to\R^p$ and
$H\colon\mathbb D\to\R^q$ are conformal minimal immersions and that
$a,b$ are holomorphic functions on $\mathbb D$ with no common zero.
Then the equation
\[
                       F_z=(aG_z,bH_z)
\]
determines a conformal minimal immersion into $\R^{p+q}$ up to
translation. For every compactly supported smooth real field
$V=(U,W)$ along $F$,
\begin{equation}\label{eq:sum}
                I_F(V)\geq I_G(U)+I_H(W).
\end{equation}
In particular, $F$ is stable whenever $G$ and $H$ are stable.
\end{lemma}

\begin{proof} By the above Lemma, $G_z,H_z$ are both holomorphic and $G_z\cdot G_z=0=H_z\cdot H_z$. 
Letting 
$$F_z=2\mathrm{Re}\int_0^z(aG_z,bH_z)dz,$$
then $F_z=(aG_z,bH_z)$ is holomorphic  nowhere zero and $F_z\cdot F_z=a^2G_z\cdot G_z+b^2 H_z\cdot H_z=0$. Thus $F$ is a conformal minimal immersion by Lemma \ref{mse under conformal coordinate}.  Moreover, the Cauchy--Schwarz
inequality implies
\[
 \frac{|aG_z\cdot U_z+bH_z\cdot W_z|^2}
      {|a|^2|G_z|^2+|b|^2|H_z|^2}
 \leq
 \frac{|G_z\cdot U_z|^2}{|G_z|^2}
 +\frac{|H_z\cdot W_z|^2}{|H_z|^2}.
\]
 As $|V_z|^2=|U_z|^2+|W_z|^2$, substitution into
\eqref{eq:ambient-index} proves \eqref{eq:sum}.
\end{proof}

Below we are going to choose $a,b, G,H$ such that $F$ is complete stable minimal embedding but not holomorphic in $\mathbb{R}^6.$  In fact, $H(z)=(x,y)$, $G$ is a spiral perturbation of a point chosen to destroy the holomorphicity, and $\Phi'=(a,b)$ is chosen such that $F$ is complete.

\subsection{A stable incomplete disc in four-space}
For  $0<\varepsilon<\varepsilon_0= \sqrt{\frac{\lambda_1(\mathbb{D})}{2\cosh 2}}$, we set
$c=\sqrt{1+\varepsilon^2}$ and
\begin{equation}\label{eq:seed}
 Y(z)=(1,-ic,\varepsilon\cos z,\varepsilon\sin z),\qquad
 G(z)=\operatorname{Re}\int_0^z Y(\zeta)\,\dd\zeta .
\end{equation}
Since $Y\cdot Y=0, Y_{\bar{z}}=0$ and $2G_z=Y$ never vanishes, $G$ is a
conformal minimal immersion by Lemma \ref{mse under conformal coordinate}. The two
identities
$$
                 Y\cdot Y'=0,\qquad Y'\cdot Y'=\varepsilon^2
$$
implie $F_z=(a G_z,b H_z)=(\frac{1}{2}a Y,\text{constant})$, hence  $2F_{zz}=a'Y+aY'$ and 
\begin{align}\label{eq:obstruction}
4F_{zz}\cdot F_{zz}=\varepsilon^2 a^2,
\end{align}
which will allow us to detect the failure of holomorphicity after the construction of the complete disc $F$.

To verify stability, noting $I_G(V)=I_G(V^{\bot})$,  we can suppose that $U$ is a compactly supported smooth
real normal field along $G$. Differentiating $Y\cdot U=0$ yields
$Y\cdot U_z=-Y'\cdot U$. Since $|Y|^2\geq2$ and
$|Y'|^2=\varepsilon^2\cosh(2y)\leq\varepsilon^2\cosh 2$,
\eqref{eq:ambient-index} implies
\begin{align*}
 I_G(U)
 =\int_{\mathbb D}
    \left(|\nabla U|^2-8\frac{|Y'\cdot U|^2}{|Y|^2}\right)\dxdy\geq \left(\lambda_1(\mathbb{D})-4\varepsilon^2\cosh 2\right)
       \int_{\mathbb D}|U|^2\dxdy \ge 0 .
\end{align*}
for $\varepsilon\le \varepsilon_0$.
Here $\nabla$ is the Euclidean derivative in the parameter disc.

\subsection{Completeness and the obstruction to holomorphicity}
\begin{proof}[Proof of Theorem~\ref{thm:six}]
We first carry out the construction for any complete holomorphic
embedding $\Phi=(A,B)\colon\mathbb D\to\C^2$. A unitary change of
coordinates places the complex tangent line at $\Phi(0)$ along the
second coordinate axis. Thus, writing $a=A'$ and $b=B'$, we have
\[
                        a(0)=0,\qquad b(0)\ne0 .
\]
Completeness ensures that $a$ is not identically zero. Otherwise $B:\mathbb{D}\to \mathbb{C}$ is an embedding and $B(\mathbb{D})\subset \mathbb{C}$ is  a complete flat topological disk, which  is holomorphic (hence equal  by the Riemann mapping theorem) to $\mathbb{C}$. Thus $B^{-1}:\mathbb{C}\to \mathbb{D}$ is a non-trivial holomorphic map, which contradicts to the Liouville's theorem.

With $Y$ as in \eqref{eq:seed} and $e=(1,-i)\in\C^2$, we define
\begin{equation}\label{eq:six-disc}
  F(z)=\operatorname{Re}\int_0^z
      \big(a(\zeta)Y(\zeta),b(\zeta)e\big)\,\dd\zeta
      \ \in\R^4\oplus\R^2 .
\end{equation}
Since $\mathrm{Re}(x+iy, -i(x+iy))=(x,y)$, we know when $\varepsilon=0$,  $$F=\mathrm{Re}(A,-iA,0,0,B,-iB)-\mathrm{Re}(A(0),-iA(0),0,0,B(0),-iB(0)),$$ which  recovers $\Phi-\Phi(0)$ in
the coordinate four-plane $\{v_3=v_4=0\}$. To see why stability
persists for $0<\varepsilon\leq \varepsilon_0$, we observe that the planar
disc $H(z)=(x,y)$ is stable and satisfies $2H_z=e$.
Moreover, $a$ and $b$ have no common zero because $\Phi$ is an
immersion. Lemma~\ref{lem:sum} now shows that $F$ is a stable
conformal minimal immersion.

The first two entries of $Y$ were chosen so that the real linear
map
\[
 P\colon\R^6\longrightarrow\C^2,\qquad
 P(v)=(v_1+i v_2/c,\,v_5+i v_6)
\]
has operator norm one and satisfies
\begin{equation}\label{eq:recover}
                  P\circ F=\Phi-\Phi(0).
\end{equation}
Consequently $F$ is injective and its inverse on its image is
continuous, since $\Phi$ is an embedding. Furthermore
$|\dd F(\xi)|\geq|\dd\Phi(\xi)|$ implies the completeness.

If a real vector $(v,w)\in\R^4\oplus\R^2$ is orthogonal to all
tangent planes of $F$, then
\[
                 a(z)\,v\cdot Y(z)+b(z)\,w\cdot e=0 .
\]
At $z=0$ this identity implies $w\cdot e=0$, and hence $w=0$.
Since $a\not\equiv0$, we obtain $v\cdot Y\equiv0$. The linear
independence of $1,\cos z,\sin z$ implies $v_3=v_4=0$ and
$v_1-icv_2=0$. As $v$ is real, it follows that $v=0$. Thus $F$ is
linearly full.

Moreover, Lemma \ref{mse under conformal coordinate} and \eqref{eq:obstruction} implies $F$ is not holomorphic with respect to any constant orthogonal  complex structure $J$ on $\mathbb{R}^6$. 

It remains to choose the initial holomorphic embedding. For the
proper example we take a proper holomorphic embedding of $\mathbb D$
into $\C^2$, whose existence follows, for instance, from
Globevnik \cite[Theorem~1.1]{G}. Properness implies completeness of
$\Phi$, and \eqref{eq:recover} implies properness of $F$ in $\R^6$.

For the bounded example we take a complete holomorphic embedding
of $\mathbb D$ into the unit ball of $\C^2$ as in Alarc\'on,
Globevnik and L\'opez \cite[Corollary~1.2]{AGL}. The last two
coordinates of $F$ are bounded because $B$ is bounded. For the
first four coordinates, integration by parts yields
\[
 \int_0^z A'(\zeta)Y(\zeta)\,\dd\zeta
 = A(z)Y(z)-A(0)Y(0)-\int_0^z A(\zeta)Y'(\zeta)\,\dd\zeta .
\]
Since $A,Y,Y'$ are bounded, integration along the segment from $0$
to $z$ bounds the right-hand side uniformly on $\mathbb D$.
\end{proof}

The obstruction \eqref{eq:obstruction} persists under an isometric
linear inclusion $\R^6\hookrightarrow\R^{2n}$ for $n\geq3$.
Stability also persists, since the additional normal directions
contribute only their Dirichlet energy to the second variation.
Thus four is the largest even ambient dimension in which
completeness and stability alone force holomorphicity.

\subsection*{Use of artificial intelligence}
OpenAI's Codex was used to develop the proof, including the
duality argument, the quaternionic position matrix construction,
and the examples in six-space, and to draft and revise the manuscript.
The authors take full responsibility for the contents of this article.

\end{document}